\documentclass[a4paper, 11pt]{amsart}

\usepackage{epsfig}
\usepackage{amsthm,amsfonts}
\usepackage{amssymb,graphicx,color}
\usepackage[all]{xy}
\usepackage{cancel} %\cancel{}, \bcancel{}, \xcancel{}
\usepackage{verbatim}
\usepackage{hyperref}
\usepackage{enumitem}
\usepackage{comment}
\usepackage{tikz-cd}

\newtheorem{innercustomthm}{Theorem}
\newenvironment{customthm}[1]
  {\renewcommand\theinnercustomthm{#1}\innercustomthm}
  {\endinnercustomthm}

\newtheorem{theorem}{Theorem}[section]
\newtheorem*{theorem*}{Theorem}
\newtheorem{lemma}[theorem]{Lemma}

\newtheorem{example}[theorem]{Example}

\newcommand{\C}{\mathbb{C}}

\begin{document}

\title[Punctured cones are homologically singular]
{Punctured cones in the complex affine space are homologically singular}

\author[J. E. Sampaio]{Jos\'e Edson Sampaio}
\address{Jos\'e Edson Sampaio: Departamento de Matem\'atica, Universidade Federal do Cear\'a,
	      Rua Campus do Pici, s/n, Bloco 914, Pici, 60440-900, 
	      Fortaleza-CE, Brazil.} 
 \email{edsonsampaio@mat.ufc.br}



\thanks{The author was partially supported by CNPq-Brazil grant 303375/2025-6 and 404611/2025-7. This work was supported by the Serrapilheira Institute (grant number Serra -- R-2110-39576).}

\begin{abstract}
In 1967, D. Prill proved that if $V$ is a $d$-dimensional homogeneous algebraic set such that $\pi_j(V\setminus \{0\})=0$ for $0\leq j\leq 2d-2$, then $V$ is a linear subspace. In this note, we present a proof of the homological version of that result, i.e., we prove that if $V$ is a $d$-dimensional homogeneous algebraic set such that $\tilde H_j(V\setminus \{0\})=0$ for $0\leq j\leq 2d-2$, then $V$ is a linear subspace.
\end{abstract}

\maketitle
\section{Introduction}
In 1961, D. Mumford, in his famous article \cite{Mumford:1961}, proved that a complex algebraic surface with a normal singularity at $x_0$ is smooth at $x_0$ if and only if its link at $x_0$ is simply connected. Unfortunately, this result does not hold true for dimensions greater than 2, as was proved by F. Brieskorn in \cite{Brieskorn:1966}. For instance, he proved
that the hypersurface $X = \{(x, y, z, w) \in \C^4;x^2 + y^2+ z^2 = w^3\}$, which has a normal singularity at 0, is topologically regular at $0$ (i.e., there is an open neighbourhood $U$ of $0$ such that $X \cap  U$ is homeomorphic to some open Euclidean ball), but it is not smooth at $0$.

So, to obtain a result like Mumford's theorem in higher dimensions, we have to impose more conditions on the sets or on the regularity. There are some results in this direction; for instance, see results imposing embedded topological regularity in \cite{ACampo:1973} and \cite{Le:1973}; Lipschitz regularity in \cite{BirbrairFLS:2016}, \cite{Sampaio:2015}, \cite{Sampaio:2016}, and \cite{FernandesS:2023}; H\"older regularity and log-Lipschitz regularity in \cite{Sampaio:2025}, etc. A very interesting result in this direction was proved by D. Prill in \cite{Prill:1967}. The result is the following:

\begin{theorem}\label{thm:prill_thm}
Let $V\subset \C^n$ be a $d$-dimensional homogeneous algebraic set. If $\pi_j(V\setminus \{0\})=0$ for $0\leq j\leq 2d-2$, then $V$ is a linear subspace. 
\end{theorem}
    This result was used in several works; for example, see \cite{BirbrairFLS:2016}, \cite{FernandesS:2020}, \cite{Sampaio:2020}, \cite{Sampaio:2020b}, \cite{Sampaio:2023}, \cite{SampaioS:2025}, etc.

In this article, we prove that it is enough to require the vanishing of the reduced homology groups.

\begin{customthm}{\ref*{generalized_prill_thm}}
Let $V\subset \C^n$ be a $d$-dimensional homogeneous algebraic set. If $\tilde H_j(V\setminus \{0\})=0$ for $0\leq j\leq 2d-2$, then $V$ is a linear subspace. 
\end{customthm}

When the link has the homology of a sphere, a proof of Theorem \ref{generalized_prill_thm} appears implicitly in the proof of Theorem 131 in \cite{FernandezHPS:2022}. Since the result in \cite{FernandezHPS:2022} was not the main aim there, the proof of it is not detailed enough. Here, we provide a detailed proof, and we use a different interpretation of the degree of an algebraic set. Note that having the homology of a sphere is not an additional assumption on the link: under the hypothesis of Theorem \ref{generalized_prill_thm}, it follows from the Gysin sequence of the $\mathbb{S}^1$-bundle $V\cap \mathbb{S}^{2n-1}\to \mathbb{P}(V)$.  

Note that the author in \cite{Sampaio:2025} proved Theorem \ref{generalized_prill_thm} when $V=V(f_1,...,f_k)=\{z\in \C^n;f_1(z)=...=f_k(z)=0\}$ and $n\geq k+4$. Here, we follow the ideas used in \cite{Sampaio:2025} but now without extra requirements.

Note that requiring the vanishing of the reduced homology groups does not imply the vanishing of the homotopy groups for links of complex analytic sets, even for weighted homogeneous hypersurfaces.
\begin{example}
Let $X=\{(x,y,z)\in \C^3; x^2+y^3+z^5=0\}$. We have that $\tilde H_j(X\setminus \{0\})=0$ for $j\in \{0,1,2\}$, but $\pi_1(X\setminus \{0\})\not =0$.
\end{example}

It also does not hold true for semialgebraic cones.  
\begin{example}
Let $X=\{(x,y,z)\in \C^3; x^2+y^3+z^5=0\}$ and $Y=\{tv;t\geq 0 \text{ and } v\in X\cap \mathbb{S}^5\}$. We have that $\tilde H_j(Y\setminus \{0\})=0$ for $j\in \{0,1,2\}$, but $\pi_1(Y\setminus \{0\})\not =0$.
\end{example}

We cannot expect a result like Theorem \ref{generalized_prill_thm} by asking only for the vanishing of the reduced Betti numbers of the link of a complex cone. 
\begin{example}
Let $V=\{(x,y,z)\in \C^3; x^2+y^2+z^2=0\}$. We have that $\tilde b_j(V\setminus \{0\})=0$ for $j\in \{0,1,2\}$, but $V$ is not a linear subspace.
\end{example}

\section{Proof of the theorem}
\begin{theorem}\label{generalized_prill_thm}
Let $V\subset \C^n$ be a $d$-dimensional homogeneous algebraic set. If $\tilde H_j(V\setminus \{0\})=0$ for $0\leq j\leq 2d-2$, then $V$ is a linear subspace. 
\end{theorem}
\begin{proof}
If $d=0$, then $V=\{0\}$ and there is nothing to prove. Thus, we assume that $d\geq 1$. In particular, $V\setminus\{0\}\neq\emptyset$.

Let $f_1,...,f_k\in \C[z_1,...,z_n]$ be homogeneous polynomials such that $V=V(f_1,...,f_k)=\{z\in \C^n;f_1(z)=...=f_k(z)=0\}$. 
Let $m$ be a positive integer such that $N:=n+m\geq k+4$. Let $W=V\times \C^m$.

We need the following result proved in result 5.7.4 (Corollary 1) in \cite{Brown:2006}.
\begin{lemma}
Let $A$ and $B$ be compact and Hausdorff spaces. Then there is a homeomorphism $\mu\colon Cone(A)\times Cone(B)\to Cone(A*B)$ such that $\mu(v_A,v_B)=v_{A*B}$, where $A * B$ denotes the join of $A$ and $B$, $Cone(Z)$ is the topological cone over $Z$, and $v_Z$ is the vertex of $Cone(Z)$.
\end{lemma}

Consequently, $W^*:=W\setminus \{0\}=(V\times \C^m)\setminus \{0\}$ is homotopy equivalent to $L*\mathbb{S}^{2m-1}$, where $L=V\cap \mathbb{S}^{2n-1}$.

It is a standard result that the join $A * B$ of two non-empty finite CW complexes $A$ and $B$ is homotopy equivalent to the suspension of the smash product:
\begin{equation}\label{eq:relation_join-smash-suspension}
    A * B \simeq \Sigma(A \wedge B),
\end{equation}
where $A \wedge B$ denotes the smash product of $A$ and $B$, and $\Sigma(Z)$ denotes the (reduced) suspension of the topological space $Z$.
Recall that by definition, the smash product is the quotient space $A \wedge B = (A \times B) / (A \vee B)$, where $A \vee B$ denotes the wedge of $A$ and $B$.

So, $L * \mathbb{S}^{2m-1} \simeq \Sigma( L\wedge \mathbb{S}^{2m-1})$. Denoting by $\Sigma^{2m} (L)$ the $2m$-th iterated suspension of $L$, we obtain that $L * \mathbb{S}^{2m-1} \simeq \Sigma^{2m} (L)$. Taking the reduced homology of a suspension shifts the degrees upward by 1, so applying it $2m$ times directly yields $\widetilde{H}_{i}(W^*) \cong \widetilde{H}_{i}(\Sigma^{2m}(L)) \cong \widetilde{H}_{i-2m}(L)$ for all $i$. 

Since $\tilde H_j(L)=0$ for all $0\leq j\leq 2d-2$, we obtain $\tilde H_j(W^*)=0$ for all $0\leq j\leq 2(d+m)-2$.

It follows from \cite[Claim 4.1.3]{Sampaio:2025} that $W$ is a linear subspace, but for the convenience of the reader, we present the proof here.

Let $\mathbb{P} = \mathbb{C}\mathbb{P}^{N-1}$ and let $\widetilde{W} = \mathbb{P}(W) \subset \mathbb{P}$ be the projective variety associated with the affine cone $W$. Let $U=\mathbb{P}\setminus \widetilde{W}$.

We are going to prove that $H_l(U)=0$ for all $l\geq N-1+k$. 

We proceed by induction on $k$. Indeed, if $k=1$, then this follows from the Andreotti–Frankel theorem (see \cite{AndreottiF:1959}), since $\mathbb{P}\setminus \mathbb{P}V(f_1)$ is a smooth affine variety of complex dimension $N-1$. 

Assume that $H_l(\mathbb{P}\setminus \mathbb{P}V(g_1,...,g_{k-1}))=0$ for all $l\geq N-1+k-1$, and any homogeneous polynomials $g_1,...,g_{k-1}\in\C[z_1,...,z_N]$. We have $U=U'\cup U_k$, where $U_k=\mathbb{P}\setminus \mathbb{P}V(f_k)$ and $U'=\mathbb{P}\setminus \mathbb{P}V(f_1,...,f_{k-1})$. By the hypothesis of induction, $H_{l}(\mathbb{P}\setminus \mathbb{P}V(f_kf_1,...,f_kf_{k-1}))=0$ for all $l\geq N-1+k-1$. By the Mayer-Vietoris sequence, we obtain $H_l(\mathbb{P}\setminus \mathbb{P}V(f_1,...,f_{k}))=0$ for all $l\geq N-1+k$.

By Alexander Duality, we have $H^s(\mathbb{P},\widetilde{W})=H_{2(N-1)-s}(U)$. We have proved above that $H_{2(N-1)-s}(U)=0$ if $2(N-1)-s\geq N-1+k$. So, $ H^s(\mathbb{P},\widetilde{W})=0$ if $s\leq N-1-k$.
Since $N\geq k+4$, $H^2(\mathbb{P},\widetilde{W})=H^3(\mathbb{P},\widetilde{W})=0$.
Consider the long exact sequence in cohomology for the pair $(\mathbb{P}, \widetilde{W})$:
\[ \dots \to H^2(\mathbb{P}, \widetilde{W}) \to H^2(\mathbb{P}) \xrightarrow{j^2} H^2(\widetilde{W}) \to H^3(\mathbb{P}, \widetilde{W}) \to \dots \]
Because $H^2(\mathbb{P}, \widetilde{W}) = 0$ and $H^3(\mathbb{P}, \widetilde{W}) = 0$, the morphism $j^2 \colon H^2(\mathbb{P}) \to H^2(\widetilde{W})$ induced by the inclusion $j\colon \widetilde{W}\to \mathbb{P}$ is an isomorphism.

Note that the integral cohomology algebra $H^{\bullet}(\mathbb{P})$ is a truncated polynomial algebra $H^{\bullet}(\mathbb{P}) = \mathbb{Z}[\alpha]/(\alpha^N)$ generated by an element $\alpha$ of degree 2 (\cite[Chapter 5, Proposition 1.6]{Dimca:1992}). Thus, $\alpha_W = j^2(\alpha)$ is a generator of $H^2(\widetilde{W})$.

Now, consider $W^*\cap \mathbb{S}^{2N-1}$ as the total space of an $\mathbb{S}^1$-bundle over $\widetilde{W}$, $\pi\colon W^*\cap \mathbb{S}^{2N-1}\to\widetilde{W}$. This bundle is the restriction to $\widetilde{W}$ of the Hopf bundle $\mathbb{S}^{2N-1}\to\mathbb{P}$, so its Euler class is $\pm\alpha_W$. The associated Gysin sequence in cohomology leads to the following exact sequence: 
\[
\begin{tikzcd}
   \cdots\longrightarrow  H^{2p+1}(W^*) \longrightarrow  H^{2p}(\widetilde{W}) \ar[r, "\psi_p"]&  H^{2p+2}(\widetilde{W}) \longrightarrow   H^{2p+2}(W^*) \longrightarrow   \cdots
\end{tikzcd}
\]
where $\psi_p$ is the cup product with $\pm\alpha_W$. By assumption, we have $\tilde{H}_i(W^*) = 0$ for $0 \leq i \leq 2(m+d)-2$, which, by the Universal Coefficient Theorem, implies $H^i(W^*) = 0$ for all $1 \leq i \leq 2(m+d)-2$. 
Because these groups vanish, we obtain that $\psi_p$ is an isomorphism for all $p \in \{1, \dots, m+d-2\}$. In particular, this implies that $H^{2(m+d)-2}(\widetilde{W}) \cong \mathbb{Z}$, and $\alpha_W^{d+m-1}$ is a generator of $H^{2(m+d)-2}(\widetilde{W})$. Moreover, $H^{2p}(\widetilde{W})\cong\mathbb{Z}$, and hence $H_{2p}(\widetilde{W})$ has rank $1$, for all $0\leq p\leq d+m-1$ (for $p=0$, because $\widetilde{W}$ is connected).

It follows that $\widetilde{W}$ is irreducible. Indeed, otherwise let $X$ be an irreducible component of $\widetilde{W}$ of dimension $d+m-1$, let $Y$ be the union of the other irreducible components, and let $e=\dim Y$. Since no irreducible component of $Y$ is contained in $X$, we have $\dim (X\cap Y)<e$, so $H_{2e}(X\cap Y)=0$ and, by the Mayer-Vietoris sequence, the map $H_{2e}(X)\oplus H_{2e}(Y)\to H_{2e}(\widetilde{W})$ is injective. Both $H_{2e}(X)$ and $H_{2e}(Y)$ have positive rank, since each contains the class of an $e$-dimensional subvariety, which is non-zero in $H_{2e}(\mathbb{P})$. Thus, $H_{2e}(\widetilde{W})$ has rank at least $2$, which is a contradiction.

Let $E_l$ be a generic linear subspace in $\mathbb{P}$ of dimension $l$. Then $\deg(\widetilde{W}) = \#(\widetilde{W} \cap E_{N-(d+m)})$ and $j_*[\widetilde{W}] = \deg(\widetilde{W})[E_{d+m-1}]$ in $H_{2(d+m-1)}(\mathbb{P})$, where $[A]$ denotes the fundamental class of $A$. Hence, pushing forward the evaluation to the ambient space $\mathbb{P}$, we have:
$$
\begin{array}{lll}
\langle \alpha_W^{d+m-1}, [\widetilde{W}] \rangle &=& \langle j^{2(d+m-1)}(\alpha^{d+m-1}), [\widetilde{W}] \rangle\\ 
                                                  &=& \langle \alpha^{d+m-1}, j_*[\widetilde{W}] \rangle\\ 
                                                  &=& \langle \alpha^{d+m-1}, \deg(\widetilde{W})[E_{d+m-1}] \rangle\\ 
                                                  &=& \deg(\widetilde{W})\langle \alpha^{d+m-1}, [E_{d+m-1}] \rangle = \deg(\widetilde{W}).
\end{array}
$$
Then, $\alpha_W^{d+m-1} = \deg(\widetilde{W}) \cdot g$, where $g$ is a generator of $H^{2(m+d)-2}(\widetilde{W})$. Since $\alpha_W^{d+m-1}$ is itself a generator of $H^{2(m+d)-2}(\widetilde{W})$, we have $\deg(\widetilde{W}) = 1$.

Therefore, $\widetilde{W}$ is a linear subspace in $\mathbb{P}$, which implies that its affine cone $W=V\times \C^m$ is a linear subspace of $\mathbb{C}^N$. Therefore,  $V$ is a linear subspace of $\mathbb{C}^n$.
\end{proof}

\end{document}